\documentclass[11pt]{amsart}
\usepackage{amssymb}
\usepackage{amsmath}
\usepackage[numbers]{natbib} 
\usepackage{url}      
\usepackage{amsthm}
\usepackage{graphicx}
\usepackage[active]{srcltx}
\allowdisplaybreaks
\def\bint{{\ifinner\rlap{\bf\kern.25em--}
\int\else\rlap{\bf\kern.45em--}\int\fi}\ignorespaces}

\def\bbint{{\ifinner\rlap{\bf\kern.25em--}
\hspace{0.078cm}\int\else\rlap{\bf\kern.45em--}\int\fi}\ignorespaces}

\newtheorem{thm}{Theorem}[section]
\newtheorem{lem}{Lemma}[section]

\numberwithin{equation}{section}

\begin{document}

\title{The product of bounded simply connected planar $W^{1,1}$-extension domains}

\author{Jianpeng Li}

\address{School of Mathematical Sciences, Beihang University,
	No.~9, South Third Street, Shahe Higher Education Park,
	Changping District, Beijing 102206, P.~R.~China}

\email{li\_jp@buaa.edu.cn}

\thanks{This work was supported by the National Natural Science Foundation of China (Grant No. 12301111) and the Beijing Natural Science Foundation Youth Science Fund Key Project (Grant No. JQ26002).}

\begin{abstract}
	We prove that the Cartesian product of two bounded simply connected planar domains is a $W^{1,1}$-extension domain if and only if both factors are $W^{1,1}$-extension domains.
\end{abstract}

\maketitle
\enlargethispage{3pt}

\section{Introduction}

The study of Sobolev extension domains goes back to the classical work of Calder\'on \cite{Calderon1961} and Stein \cite{Stein1970} on Lipschitz domains. Jones \cite{Jones1981} extended these results to the more general class of uniform domains. Since then, the geometric characterization of Sobolev extension domains has been extensively studied. See, for example, \cite{HKT2008,KRZ2015,YZ,Shvartsman2010} and the references therein.

Let $\Omega\subset\mathbb{R}^{n}$ be a domain and $1\leq p\leq\infty$. We denote by $W^{1,p}(\Omega)$ the Sobolev space of functions $u\in L^{p}(\Omega)$ whose first-order distributional partial derivatives belong to $L^{p}(\Omega)$, equipped with the norm
\[
\|u\|_{W^{1,p}(\Omega)}=\sum_{0\leq|\alpha|\leq 1}\|D^{\alpha}u\|_{L^{p}(\Omega)}.
\]
A domain $\Omega\subset\mathbb{R}^{n}$ is called a $W^{1,p}$-extension domain if there exists a constant $C\geq 1$ such that for every $u\in W^{1,p}(\Omega)$, there exists a function $Eu\in W^{1,p}(\mathbb{R}^{n})$ satisfying $Eu|_{\Omega}=u$ almost everywhere and
\[
\|Eu\|_{W^{1,p}(\mathbb{R}^{n})}\leq C\|u\|_{W^{1,p}(\Omega)}.
\]

Koskela and Zhu \cite{KZ2020} proved that for $1<p\leq\infty$, the product $\Omega_1\times\Omega_2$ of two domains $\Omega_1\subset\mathbb{R}^{n}$ and $\Omega_2\subset\mathbb{R}^{m}$ is a $W^{1,p}$-extension domain if and only if both $\Omega_1$ and $\Omega_2$ are $W^{1,p}$-extension domains. The corresponding problem for $p=1$ is still open.

The geometric characterization of bounded simply connected planar Sobolev extension domains has a long history. The case $p=2$ goes back to the work of Vodop'yanov, Gol'dshtein and Latfullin \cite{VGL1979}, Vodop'yanov, Gol'dshtein and Reshetnyak \cite{VGR1979}, and Jones \cite{Jones1981}. For $2<p<\infty$, the necessity of the geometric condition follows from the work of Buckley and Koskela \cite{BK1996}, while its sufficiency was established by Shvartsman \cite{Shvartsman2010}. The case $1<p<2$ was settled by Koskela, Rajala and Zhang \cite{KRZ2015}, who subsequently obtained the endpoint characterization for $p=1$ in \cite{YZ}. At the endpoint, their criterion requires that any two points of the complement can be joined there by a curve of controlled length that meets the boundary in a set of zero $\mathcal H^1$-measure. However, their construction relies heavily on the particular geometric and topological properties of simply connected planar domains and does not seem to admit a direct generalization to higher dimensions.

In this paper, we establish the following endpoint counterpart of the product theorem of Koskela and Zhu \cite{KZ2020} for bounded simply connected planar domains.

\begin{thm}\label{thm1}
	Let $\Omega_1,\Omega_2\subset\mathbb{R}^{2}$ be bounded simply connected domains. Then $\Omega_1\times\Omega_2$ is a $W^{1,1}$-extension domain in $\mathbb{R}^{4}$ if and only if both $\Omega_1$ and $\Omega_2$ are $W^{1,1}$-extension domains.
\end{thm}

Our proof of Theorem~\ref{thm1} is based on the construction by Koskela, Rajala and Zhang \cite{YZ} in their study of Sobolev extension domains in the plane. We use their extension operator to construct an extension operator on the product domain of two bounded simply connected planar $W^{1,1}$-extension domains.

\section{Preliminaries}
We recall the following characterization of planar $W^{1,1}$-extension domains from \cite[Theorem 1.1 and Corollary 1.3]{YZ}.
 \begin{thm}\label{thm2}
	Let $\Omega \subset \mathbb{R}^{2}$  be a bounded simply connected domain. Then $\Omega$ is a $W^{1,1}$-extension domain if and only if there exists a constant $C<\infty$ such that for each pair $x,y \in \Omega^{c}$ of points there exists a curve $\gamma \subset \Omega^{c}$ connecting $x$ and $y$ with $l(\gamma) \leq C|x-y|$ and that $\mathcal{H}^1(\gamma \cap \partial \Omega) = 0$, where $\mathcal{H}^1$
	denotes the 1-dimensional Hausdorff measure.
	
	In particular, let $\Omega$ be a Jordan domain. Then $\Omega$ is a $W^{1,1}$-extension domain if and only if the complementary domain $\widetilde{\Omega}:=\mathbb{R}^2\setminus\overline{\Omega}$ is quasiconvex.
\end{thm}

\textbf{Construction of the extension operator}: Let $\Omega$ be a Jordan domain and suppose that the complementary domain $\widetilde{\Omega}$ is $C_{1}$-quasiconvex. We reformulate the construction of the extension operator of \cite{YZ} as follows.

Let $\varphi: \overline{\mathbb{D}} \rightarrow \bar{\Omega}$ be the homeomorphism which is conformal inside $\mathbb{D}$ and satisfies $\varphi(0)=x_{0}$, where $x_{0}$ is a John center of $\Omega$. Such a homeomorphism exists by the Riemann mapping theorem and the Caratheodory-Osgood theorem since $\Omega$ is Jordan. Moreover we denote by $\widetilde{\varphi}: \overline{\widetilde{\Omega}} \rightarrow \mathbb{R}^{2} \backslash \mathbb{D}$  a homeomorphism which is conformal in $\widetilde{\Omega}$. 

Fix $k_{0} \in \mathbb{N}$ large enough determined only by $\Omega$. Let $A_{1}=B\left(0, \frac{1}{2}\right)$ and
$$A_{k}=B\left(0,1-2^{-k}\right) \backslash B\left(0,1-2^{-k+1}\right), k \geq 2.$$ For each $k \geq 1$, the radial rays passing through the points $x_{k}^{(j)}=e^{j 2^{-k-k_{0}} \pi i}$ with $1 \leq j \leq 2^{k+k_{0}+1}$ divide $A_{k}$ into $2^{k+k_{0}+1}$ subsets. We denote them by $D_{k}^{(j)}$ with $1 \leq j \leq$ $2^{k+k_{0}+1}$. Here the upper indices are labeled anticlockwise from the positive real axis. Define $Q_{k}^{(j)}=\varphi\left(D_{k}^{(j)}\right)$, and $z_{k}^{(j)}=\varphi\left(x_{k}^{(j)}\right)$ with $x_{k}^{(0)}=x_{k}^{\left(2^{k+k_{0}+1}\right)}$. 

Denote by  $\gamma^{(j)}_k$ the hyperbolic geodesic of $\widetilde{\Omega}$ connecting $z^{(j-1)}_k$ and $z^{(j)}_k$. Denote by $R^{(j)}_k$ the hyperbolic triangle enclosed by $\gamma_k^{(j)}$, $\gamma_{k+1}^{(2j-1)}$, $\gamma_{k+1}^{(2j)}$. 
Denote the preimage under $\widetilde{\varphi}$ of the midpoint of each arc $ \widetilde{\varphi}\left(\gamma_{1}^{(j)}\right)$ by $z_{0}^{(j)}$, and the corresponding hyperbolic geodesic connecting $z_{0}^{(j)}$ and $z_{0}^{(j+1)}$ by $\gamma_{0}^{(j)}$; here $z_{0}^{\left(2^{k_{0}+2}+1\right)}=z_{0}^{(1)}$. Then with the help of $\gamma_{1}^{(j)}$ we obtain $2^{k_{0}+2}$ closed hyperbolic triangles $R_{0}^{(j)}$ such that every $R_{0}^{(j)}$ is enclosed by $\gamma_{0}^{(j)}, \gamma_{1}^{(j)}$ and $\gamma_{1}^{(j+1)}$, here $\gamma_{1}^{\left(2^{k_{0}+2}+1\right)}=\gamma_{1}^{(1)}$.

All side values below are prescribed on the relative interiors of the sides, excluding every vertex of the decomposition. At these vertices we set the triangle functions equal to zero. For a hyperbolic triangle $R_{k}^{(j)}$, define

$$
\phi_{k}^{(j)}(x)= \begin{cases}a_{k}^{(j)} & x \in \gamma_{k}^{(j)} \cap R_{k}^{(j)}, \\ a_{k+1}^{(2 j-1)} & x \in \gamma_{k+1}^{(2 j-1)} \cap R_{k}^{(j)}, \\ a_{k+1}^{(2 j)} & x \in \gamma_{k+1}^{(2 j)} \cap R_{k}^{(j)}\end{cases}
$$

for $k>0$, and

$$
\phi_{0}^{(j)}(x)= \begin{cases}a & x \in \gamma_{0}^{(j)}\cap R_{0}^{(j)},  \\ a_{1}^{(j)} & x \in \gamma_{1}^{( j)} \cap R_{0}^{(j)}, \\ a_{1}^{(j+1)} & x \in \gamma_{1}^{(j+1)} \cap R_{0}^{(j)}\end{cases}
$$

for $k=0$, with the convention $a_{1}^{(2^{k_{0}+2}+1)}:=a_{1}^{(1)}$, where
\[
a_{k}^{(j)}=\bint_{Q_{k}^{(j)}} u(x)\,dx,
\qquad
a=\bint_{\Omega} u(x)\,dx.
\]

We can extend $\phi_{k}^{(j)}$ to the interior of the hyperbolic triangle. Following the construction of~\cite{YZ}, we use a slightly different approach.

\begin{lem}\label{lem:weights}
	Let $R$ be a closed non-degenerate hyperbolic triangle as in \cite[Sections~3 and~5]{YZ}, with rectifiable sides $\gamma_1,\gamma_2,\gamma_3$ and vertex set $V$. Write $\ell_i=\ell(\gamma_i)$. There are nonnegative functions $b_i$ on $R\setminus V$, locally Lipschitz there, such that $\sum_{i=1}^3 b_i=1$ and $b_i=\delta_{ij}$ on $\gamma_j\setminus V$. Moreover,
	\begin{equation}\label{eq:weight-mass}
		\int_R b_i\,dx\leq C\ell_i^2,\qquad i=1,2,3.
	\end{equation}
	For every $(a_1,a_2,a_3)\in\mathbb R^3$, the function
	\begin{equation}\label{eq:interpolation}
		I_R(a_1,a_2,a_3)=\sum_{i=1}^3 a_i b_i
		=a_3+(a_1-a_3)b_1+(a_2-a_3)b_2
	\end{equation}
	takes values between $\min_i a_i$ and $\max_i a_i$ and satisfies
	\begin{equation}\label{eq:triangle-gradient}
		\int_R |\nabla I_R(a_1,a_2,a_3)|\,dx
		\leq C\sum_{1\leq i<j\leq 3}|a_i-a_j|\min\{\ell_i,\ell_j\},
	\end{equation}
	for a constant $C$ not depending on $R$ and $a_i$.
\end{lem}

\begin{proof}
	Label the sides so that $\gamma_3$ is a longest side. For $i=1,2$ put $\rho_i(z)=\operatorname{dist}(z,\partial R\setminus\gamma_i)$. For $x\in R\setminus \partial R$ set
	\[
	d_i(x)=\inf_{\theta}\int_\theta\frac{20}{\rho_i(z)}\,ds(z),
	\qquad b_i(x)=(1-d_i(x))_+,
	\]
	where $\theta$ ranges over rectifiable paths in $R$ starting from $x$ and ending on the open side $\gamma_i\setminus V$. Set $b_3=1-b_1-b_2$.
	
	If $b_i(x)>0$, choose a path of cost less than $1$ and parametrize it by arclength from its endpoint $q\in\gamma_i\setminus V$ to $x$. With $r=\rho_i(q)$ and $L$ the length of the path, the $1$-Lipschitz property of $\rho_i$ gives
	\[
	20\log(1+L/r)\leq 20\int_0^L\frac{ds}{\rho_i(\theta(s))}<1. 
	\]
	Hence $|x-q|\leq L<r/10$. The two families of balls
	\[
	\mathcal B_i=\{B(q,\rho_i(q)/10):q\in\gamma_i\setminus V\},
	\qquad i=1,2,
	\]
	satisfy $(\bigcup\mathcal B_1)\cap(\bigcup\mathcal B_2)=\varnothing$, since for centers $q_1,q_2$ on different sides both radii are at most $|q_1-q_2|/10$. Thus $b_1b_2=0$ and $b_3\geq0$. Each $\rho_i(q)$ is at most $\ell_i$, so $\{b_i>0\}$ lies in a disk of radius $2\ell_i$ about an endpoint of $\gamma_i$ for $i=1,2$. For $i=3$ use $|R|\leq C(\ell_1+\ell_2+\ell_3)^2\leq 9C\ell_3^2$. This proves \eqref{eq:weight-mass}.
	
	Joining nearby interior points by a segment in the definition of $d_i$ gives local Lipschitz continuity and $|\nabla b_i|\leq 20/\rho_i$ almost everywhere. Near a point of $\gamma_i\setminus V$, the side is smooth and $\rho_i$ is bounded below. Paths in $R$ of length comparable to the distance between nearby points therefore give a locally Lipschitz extension with $d_i=0$ on the open side. Near each point of the other open sides, $b_i$ vanishes by the ball localization above. This proves the asserted boundary values and regularity.
	
	For $i=1,2$, the $5r$-covering lemma gives disjoint balls $B_m=B(q_m,r_m/10)$ from $\mathcal B_i$, where $r_m=\rho_i(q_m)$, with $\{5B_m\}$ cover $\{b_i>0\}$. On $5B_m$ we have $\rho_i\geq r_m/2$. Since $\nabla b_i=0$ almost everywhere on $\{b_i=0\}$,
	\[
	\int_R|\nabla b_i|\,dx
	\leq \sum_m \frac{40}{r_m}|5B_m|
	\leq C\sum_m r_m\leq C\ell_i.
	\]
	Indeed, each $B_m$ contains a subarc of $\gamma_i$ of length at least $r_m/10$, since both endpoints are at distance at least $r_m$ from $q_m$. The range bound follows from the nonnegative weights summing to one. Finally, \eqref{eq:interpolation} gives
	\[
	\int_R|\nabla I_R|\,dx
	\leq C\bigl(|a_1-a_3|\ell_1+|a_2-a_3|\ell_2\bigr),
	\]
	which implies \eqref{eq:triangle-gradient} because $\ell_3$ is maximal.
\end{proof}

By this Lemma, we can define $\phi_k^{(j)}$ on the whole $R_k^{(j)}$ with controlled $W^{1,1}$ norm.

Extend 
$u \in W^{1,1}(\Omega) \cap W^{1,\infty}(\Omega)\cap C(\bar\Omega)$ to $\mathbb{R}^{2}$ by 

$$
E u(x)= \begin{cases} \eta (x)u(x), & \text { if } x \in \bar{\Omega} ,\\\eta (x) \phi_{k}^{(j)}(x), & \text { if } x \in R_{k}^{(j)} \cap \widetilde{\Omega}, \\ a\eta (x), & \text { otherwise. }\end{cases}
$$
Here $\eta \in C^{\infty}(\mathbb{R}^2)$, $supp \eta \subset B$, where $B$ is the ball of radius $4diam(\Omega)$ such that $\Omega$ is properly contained in $\frac{1}{2}B$, $0 \leq \eta \leq 1$ , $\eta(x)=1$ for all $x \in \frac{1}{2}B$, $||D\eta(x)|| \leq \frac{C}{\operatorname{diam}(\Omega)} $ for all $x  \in \mathbb{R}^2 $.

\medskip

\textbf{Definition of the extension when $\Omega$ is not Jordan. }Let $\Omega$ be a bounded simply connected planar $W^{1,1}$ -extension domain. Still let $\varphi: \mathbb{D}\rightarrow \Omega$ be the homeomorphism which is conformal and satisfies $\varphi(0)=x_0$ for a John center $x_0$ of $\Omega$. By \cite[Lemma 2.8]{YZ}, we extend $\varphi$ continuously to $\overline{\mathbb D}$. $Q_k^{(j)}$ is defined as the Jordan case.

Let $u \in W^{1, \infty}(\Omega)\cap C(\bar\Omega)$. As in the Jordan case, we define
$$
a_{k}^{(j)}=\bint_{Q_{k}^{(j)}} u(x) d x.
$$

It was shown in \cite{YZ} there still exists $\gamma_{k}^{(j)}$ like the Jordan case, and the complementary set of $\bar{\Omega}$ can be expressed as a union of countably many Jordan domains and an unbounded domain. Denote by $\gamma_{k, i}^{(j)}$ the subarc of $\gamma_{k}^{(j)}$ in a component $\widetilde{\Omega}_i$ of $\mathbb R^2\setminus\bar{\Omega}$. And $\bar{\Omega}^c$ can still be decomposed as union of some non-degenerate triangles $R_{k, i}^{(j)}$ and some other domains.

For each $x \in \gamma_{k, i}^{(j)}\cap B$, we define $E_B u(x)=a_{\mathcal{A}\left[\gamma_{k, i}^{(j)}\right]}$, where $a_{\mathcal{A}\left[\gamma_{k, i}^{(j)}\right]}$ is some $a_{k'}^{(j')}$ that depend only on $\gamma_{k, i}^{(j)}$. For a detailed definition, see \cite{YZ}. 

Next we associate to each non-degenerate $R_{k, i}^{(j)}$ in $\widetilde{\Omega}_{i}$ a function $\phi_{k}^{(j)} \in W^{1,1}\left(R_{k,i}^{(j)}\right)$ so that (there is at most one possible $i$ such that $R_{k, i}^{(j)}$ is non-degenerate, see Lemma 5.1 of \cite{YZ} ).
$$
\phi_{k}^{(j)}(x)=\left\{\begin{array}{ll}
	a_{\mathcal{A}\left[\gamma_{k, i}^{(j)}\right]}, & x \in \gamma_{k,i}^{(j)} \cap R_{k,i}^{(j)}, \\
	a_{\mathcal{A}\left[\gamma_{k+1, i}^{(2 j-1)}\right]}, & x \in \gamma_{k+1,i}^{(2 j-1)} \cap R_{k,i}^{(j)}, \\
	a_{\mathcal{A}\left[\gamma_{k+1, i}^{(2 j)}\right]}, & x \in \gamma_{k+1,i}^{(2 j)} \cap R_{k,i}^{(j)}.
\end{array} \right.
$$

We choose $\phi_{k}^{(j)}$ to be the function $\phi$ as in the Jordan case, with the given boundary values. 

The operator $E$ is defined by $Eu=\eta E_Bu$ on $B$ and $Eu=0$ outside $B$, giving
$$
E u(x)= \begin{cases}\eta(x) u(x), & x \in \bar{\Omega}, \\ \eta(x)a_{\mathcal{A}\left[\gamma_{k, i}^{(j)}\right]}, & x \in \gamma_{k, i}^{(j)}, \\ \eta(x)\phi_{k}^{(j)}(x), & x \text { is in the interior of the non-degenerate } R_{k, i}^{j}, \\ \eta(x)a_1^{(1)}& \text { otherwise. }\end{cases}
$$
Here $\eta \in C^{\infty}(\mathbb{R}^2)$, $supp \eta \subset B$, where $B$ is the ball of radius $4diam(\Omega)$ such that $\Omega$ is properly contained in $\frac{1}{2}B$, $0 \leq \eta \leq 1$ , $\eta(x)=1$ for all $x \in \frac{1}{2}B$, $||D\eta(x)|| \leq \frac{C}{\operatorname{diam}(\Omega)} $ for all $x  \in \mathbb{R}^2 $.

The interpolation is linear in the side values, which are themselves linear in $u$. We fix the weights independently of $u$, also in case of a tie for the longest side. For each side $e$ of a non-degenerate triangle $R$, let $Q(e)$ be the set over which the prescribed average is taken and $b_{R,e}$ the corresponding weight in Lemma~\ref{lem:weights}. In the non-Jordan case $Q(e)$ is determined by the ancestor $\mathcal A[e]$. We claim that
\begin{equation}\label{eq:sum-weights}
	\sum_{(R,e):\,Q(e)=Q}\int_{R\cap B} b_{R,e}(x)\,dx\lesssim |Q|.
\end{equation}
Indeed, for $Q=Q_k^{(j)}$ with $k\geq2$, all sides with $Q(e)=Q$ in a fixed component $\widetilde\Omega_i$ coincide with $\gamma_{k,i}^{(j)}$ up to endpoints. Each such arc bounds at most two triangles. Hence by \eqref{eq:weight-mass} and \cite[(5.1) and (5.8)]{YZ},
\[
	\sum_{(R,e):\,Q(e)=Q}\int_{R\cap B} b_{R,e}(x)\,dx
	\lesssim\sum_i\ell(\gamma_{k,i}^{(j)})^2
	\leq\ell(\gamma_k^{(j)})^2\lesssim |Q|.
\]
In the Jordan case the same argument applies with $\gamma_k^{(j)}$ in place of the component arcs. For the finitely many first-generation sets and for $Q=\Omega$ in the Jordan case, the left-hand side of \eqref{eq:sum-weights} is bounded by $|B|\lesssim |Q|$, since the weights are nonnegative and sum to one on each triangle.

Multiplying \eqref{eq:sum-weights} by $\bint_Q|u(z)|\,dz$ and summing over $Q$ gives the $L^1$ estimate below, since the Whitney-type sets have disjoint interiors and the remaining constant region in $B$ uses the average over $\Omega$ or $Q_1^{(1)}$. The prescribed side values, the range bound and \eqref{eq:triangle-gradient} allow us to apply the gradient and absolute continuity arguments of \cite[Sections~3 and~5]{YZ}. Thus the planar extension $E_B$ into $B$ satisfies
\[
\|E_Bu\|_{L^1(B)}\leq C\|u\|_{L^1(\Omega)},\qquad
\|\nabla E_Bu\|_{L^1(B)}\leq C\|\nabla u\|_{L^1(\Omega)}
\]
on the dense subspace $C(\bar\Omega)\cap W^{1,\infty}(\Omega)\cap W^{1,1}(\Omega)$ of $W^{1,1}(\Omega)$. Multiplication by $\eta$ and extension by zero give the bounded linear operator $E$ on $W^{1,1}(\Omega)$ by density.

Namely, for $u' \in L^{\infty} (\Omega)\cap W^{1,1}(\Omega) $, we can find a sequence of functions $\{u_n\}$ in $C(\bar\Omega)\cap W^{1,\infty}(\Omega)\cap W^{1,1}(\Omega)$, such that
$u_n\rightarrow u'$ in $W^{1,1}(\Omega)$ and $||u_n||_{L^{\infty}(\Omega)}\leq ||u'||_{L^{\infty}(\Omega)}$. Then, passing to a subsequence,

$$Eu'(x)=\lim_{n \rightarrow \infty} Eu_n(x),\quad\text{for a.e. }x \in \mathbb{R}^2$$

By the convergence of the mean values and the continuity of $\phi_k^{(j)}$ with respect to the mean values, we may choose the following representative of $Eu'$ in the non-Jordan case: 

$$
E u'(x)= \begin{cases}\eta(x) u'(x), & x \in \Omega \\ \eta(x)a_{\mathcal{A}\left[\gamma_{k, i}^{(j)}\right]}, & x \in \gamma_{k, i}^{(j)} \\ \eta(x)\phi_{k}^{(j)}(x), & x \text { is in the interior of the non-degenerate } R_{k, i}^{j} \\ \eta(x)a_1^{(1)}& \text { otherwise. }\end{cases}
$$
Here $\phi_{k}^{(j)}$ is defined as before, but replace $u$ by $u'$, for $u' \in L^{\infty} (\Omega)\cap W^{1,1}(\Omega) $.

\section{Proof of Theorem \ref{thm1}}

The first part of our main theorem will be obtained as a consequence of the following extension result.

\begin{thm}\label{secIII:extension}
	Let $\Omega_1\subset\mathbb R^2$ be a bounded simply connected $W^{1,1}$-extension domain, and $\Omega_2\subset\mathbb R^2$ be a domain. Then for every function $u\in W^{1,1}(\Omega_1\times\Omega_2)$, there exists a function $E_1u\in W^{1,1}(\mathbb R^2\times\Omega_2)$ such that $E_1u|_{\Omega_1\times\Omega_2}=u$ and
	\[
	\|E_1u\|_{W^{1,1}(\mathbb R^2\times\Omega_2)}\le C\|u\|_{W^{1,1}(\Omega_1\times\Omega_2)}
	\]
	with a positive constant $C$ independent of $u$.
\end{thm}

\begin{proof}
	Let $u\in C^\infty(\Omega_1\times\Omega_2)\cap L^\infty(\Omega_1\times\Omega_2)\cap W^{1,1}(\Omega_1\times\Omega_2)$. Write $u_y=u(\cdot,y)$. Then for almost every $y\in\Omega_2$, using the extension $E$, we set
	\[
	E_1u(x,y)=Eu_y(x)
	\]
	In order to show $E_1u\in W^{1,1}(\mathbb R^2\times\Omega_2)$, we need to show that $E_1u\in L^1(\mathbb R^2\times\Omega_2)$, and for every $\beta$ with $|\beta|=1$, we need to find a function $v_\beta\in L^1(\mathbb R^2\times\Omega_2)$, such that for every $\psi\in C_0^\infty(\mathbb R^2\times\Omega_2)$ we have
	\[
	\int_{\mathbb R^2\times\Omega_2} E_1u(x,y)D^\beta\psi(x,y)\,dx\,dy=-\int_{\mathbb R^2\times\Omega_2}v_\beta(x,y)\psi(x,y)\,dx\,dy.
	\]
	
	We divide the rest of proof into three steps.
	
	\textbf{Step 1}: In this step, we show that $E_1u\in L^1(\mathbb R^2\times\Omega_2)$ and that the $L^1$-norm of $E_1u$ is controlled by the $W^{1,1}$-norm of $u$. By the Fubini theorem, $u_y\in W^{1,1}(\Omega_1)$ for almost every $y\in\Omega_2$. Since $\Omega_1$ is a $W^{1,1}$-extension domain, $E_1u(x,y)=Eu_y(x)\in W^{1,1}(\mathbb R^2)$ and
	\[
	\|Eu_y\|_{L^1(\mathbb R^2)}\le \|Eu_y\|_{W^{1,1}(\mathbb R^2)}\le C\|u_y\|_{W^{1,1}(\Omega_1)},
	\]
	for every $y\in\Omega_2$ with $u_y\in W^{1,1}(\Omega_1)$. Then by integrating with respect to $y\in\Omega_2$, we obtain the desired result.
	
	\textbf{Step 2}: In this step, we show that there exist functions $\frac{\partial}{\partial x_i}E_1u\in L^1(\mathbb R^2\times\Omega_2)$ $(i=1,2)$ such that
	\[
	\int_{\mathbb R^2\times\Omega_2}\frac{\partial}{\partial x_i}E_1u(x,y)\psi(x,y)\,dx\,dy=-\int_{\mathbb R^2\times\Omega_2}E_1u(x,y)\frac{\partial}{\partial x_i}\psi(x,y)\,dx\,dy
	\]
	for every $\psi\in C_c^\infty(\mathbb R^2\times\Omega_2)$. For simplicity of notation, we assume that $i=1$.
	
	Fubini's theorem tells us that $u_y\in W^{1,1}(\Omega_1)$ for almost every $y\in\Omega_2$. The map $y\mapsto u_y$ is strongly measurable in $W^{1,1}(\Omega_1)$, as is seen by identifying each slice with the triple consisting of the function and its two weak derivatives in $L^1(\Omega_1)^3$. The bounded linear operator $E$ constructed in Section~2 thus gives a strongly measurable map $y\mapsto Eu_y$ in $W^{1,1}(\mathbb R^2)$. Then we set
	\begin{equation}\label{secIII:derivative}
		\frac{\partial}{\partial x_1}E_1u(x,y):=\begin{cases}
			\frac{\partial}{\partial x_1}Eu_y(x),&\text{if }y\in\Omega_2\text{ with }u_y\in W^{1,1}(\Omega_1),\\
			0,&\text{otherwise.}
		\end{cases}
	\end{equation}
	Since $Eu_y\in W^{1,1}(\mathbb R^2)$ for almost every $y\in\Omega_2$, using Fubini's theorem, we obtain
	\begin{align*}
		\int_{\mathbb R^2\times\Omega_2}\frac{\partial}{\partial x_1}E_1u(x,y)\psi(x,y)\,dx\,dy
		&=\int_{\Omega_2}\int_{\mathbb R^2}\frac{\partial}{\partial x_1}Eu_y(x)\psi(x,y)\,dx\,dy\\
		&=-\int_{\Omega_2}\int_{\mathbb R^2}Eu_y(x)\frac{\partial}{\partial x_1}\psi(x,y)\,dx\,dy\\
		&=-\int_{\mathbb R^2\times\Omega_2}E_1u(x,y)\frac{\partial}{\partial x_1}\psi(x,y)\,dx\,dy,
	\end{align*}
	which means that \eqref{secIII:derivative} gives a first order distributional derivative of $E_1u$ with respect to $x_1$. Then using the Fubini theorem twice and the fact that the linear operator $E$ from $W^{1,1}(\Omega_1)$ to $W^{1,1}(\mathbb R^2)$ is bounded, we obtain
	\begin{align*}
		\int_{\mathbb R^2\times\Omega_2}\left|\frac{\partial}{\partial x_1}E_1u(x,y)\right|dx\,dy
		&=\int_{\Omega_2}\int_{\mathbb R^2}\left|\frac{\partial}{\partial x_1}Eu_y(x)\right|dx\,dy\\
		&\le C\int_{\Omega_2}\int_{\Omega_1}\left(|u_y(x)|+\left|\frac{\partial}{\partial x_1}u_y(x)\right|+\left|\frac{\partial}{\partial x_2}u_y(x)\right|\right)dx\,dy\\
		&\le C\int_{\Omega_1\times\Omega_2}\left(|u(x,y)|+\left|\frac{\partial}{\partial x_1}u(x,y)\right|+\left|\frac{\partial}{\partial x_2}u(x,y)\right|\right)dx\,dy,
	\end{align*}
	we have obtained the desired norm estimate.
	
	\textbf{Step 3}: In this step, we show that there exist functions $\frac{\partial}{\partial y_j}E_1u\in L^1(\mathbb R^2\times\Omega_2)$ $(j=1,2)$ such that
	\[
	\int_{\mathbb R^2\times\Omega_2}\frac{\partial}{\partial y_j}E_1u(x,y)\psi(x,y)\,dx\,dy=-\int_{\mathbb R^2\times\Omega_2}E_1u(x,y)\frac{\partial}{\partial y_j}\psi(x,y)\,dx\,dy
	\]
	for every $\psi\in C_c^\infty(\mathbb R^2\times\Omega_2)$. For simplicity of notation, we assume that $j=1$.
	
	Consider the projection
	\[
	P_1:\Omega_2\to\mathbb R,
	\]
	which is defined by setting
	\[
	P_1(y)=y_2=:\check y_1 \text{ for } y=(y_1,y_2)\in\Omega_2.
	\]
	Set $S_1^{\check y_1}:=P_1^{-1}(\check y_1)\subset\Omega_2$, the preimage of $\check y_1\in P_1(\Omega_2)$. Then $S_1^{\check y_1}$ is the union of at most countably many pairwise disjoint open intervals, identifying each $(s,\check y_1)$ with $s$.
	
	Fix $\check y_1\in P_1(\Omega_2)$ such that
	\[
	\int_{S_1^{\check y_1}}\int_{\Omega_1}\left|\frac{\partial u(z,s,\check y_1)}{\partial y_1}\right|\,dz\,ds<\infty.
	\]
	By Fubini's theorem this holds for almost every $\check y_1$. Let $I$ be a component of $S_1^{\check y_1}$.
	
	Denote by $\gamma_1,\gamma_2,\gamma_3$ the three sides of a non-degenerate triangle $R$, and let $Q_i=Q(\gamma_i)$ and $b_i=b_{R,\gamma_i}$ for $i=1,2,3$. Define
	\[
	a_i(s)=\bint_{Q_i}u(z,s,\check y_1)\,dz.
	\]
	For $s,s'\in I$,
	\begin{align*}
		a_i(s)-a_i(s')&=\bint_{Q_i}\bigl(u(z,s,\check y_1)-u(z,s',\check y_1)\bigr)\,dz\\
		&=\bint_{Q_i}\int_{s'}^s\frac{\partial u(z,t,\check y_1)}{\partial y_1}\,dt\,dz,
	\end{align*}
	so $a_i(s)$ is absolutely continuous as a function of $s$ on $I$. For $x$ in the interior of $R$, choosing the representative given by the averages, we have by \eqref{eq:interpolation},
	\[
	E_1u(x,s,\check y_1)=\eta(x)\sum_{i=1}^3 b_i(x)a_i(s).
	\]
	Since the weights are independent of $s$, this function is absolutely continuous on $I$ and for almost every $s\in I$,
	\[
	\frac{\partial E_1u(x,s,\check y_1)}{\partial y_1}
	=\eta(x)\sum_{i=1}^3 b_i(x)
	\bint_{Q_i}\frac{\partial u(z,s,\check y_1)}{\partial y_1}\,dz.
	\]
	On the remaining exterior region the same argument applies to the single average over $\Omega_1$ in the Jordan case and over $Q_1^{(1)}$ otherwise. The countably many sides have planar measure zero.
	
	In order to complete the definition of $\frac{\partial E_1u}{\partial y_1}$, we define $\frac{\partial E_1u}{\partial y_1}=\frac{\partial u}{\partial y_1}$ when $(x,y)\in\Omega_1\times\Omega_2$ and $\frac{\partial E_1u}{\partial y_1}=0$ when $(x,y)\in\partial\Omega_1\times\Omega_2$. Since there are only countably many triangles, for almost every $y\in\Omega_2$ we have simultaneously for all $R$
	\[
	\int_R\left|\frac{\partial E_1u(x,y)}{\partial y_1}\right|\,dx
	\leq \sum_{i=1}^3\left(\int_{R\cap B}b_i(x)\,dx\right)
	\bint_{Q_i}\left|\frac{\partial u(z,y)}{\partial y_1}\right|\,dz.
	\]
	Summing over $R$, grouping the terms with the same $Q_i$ and applying \eqref{eq:sum-weights}, we obtain
	\[
	\sum_R\int_R\left|\frac{\partial E_1u(x,y)}{\partial y_1}\right|\,dx
	\lesssim\sum_Q |Q|\bint_Q\left|\frac{\partial u(z,y)}{\partial y_1}\right|\,dz
	\lesssim\int_{\Omega_1}\left|\frac{\partial u(z,y)}{\partial y_1}\right|\,dz.
	\]
	Including $\Omega_1$ and the remaining exterior region, whose contribution is bounded by $|B|$ times the corresponding average of $|\partial u/\partial y_1|$, gives
	\[
	\int_{\mathbb R^2}\left|\frac{\partial E_1u(x,y)}{\partial y_1}\right|dx\le C\int_{\Omega_1}\left|\frac{\partial u(x,y)}{\partial y_1}\right|dx.
	\]
	Integrating with respect to $y\in\Omega_2$, we obtain
	\[
	\int_{\mathbb R^2\times\Omega_2}\left|\frac{\partial E_1u(x,y)}{\partial y_1}\right|dx\,dy\le C\int_{\Omega_1\times\Omega_2}\left|\frac{\partial u(x,y)}{\partial y_1}\right|dx\,dy.
	\]
	
	Fix $\psi\in C_c^\infty(\mathbb R^2\times\Omega_2)$. For almost every $x$ and $\check y_1$, since $E_1u(x,s,\check y_1)$ is absolutely continuous as a function of $s$ on each component of $S_1^{\check y_1}$, we conclude that
	\[
	\int_{S_1^{\check y_1}}E_1u(x,s,\check y_1)\frac{\partial\psi(x,s,\check y_1)}{\partial y_1}\,ds=-\int_{S_1^{\check y_1}}\frac{\partial E_1u(x,s,\check y_1)}{\partial y_1}\psi(x,s,\check y_1)\,ds.
	\]
	
	Then let us show that $\frac{\partial E_1u}{\partial y_1}$ is a first order distributional derivative of $E_1u$ with respect to $y_1$-coordinate. By the Fubini theorem and the fact that $|\partial\Omega_1|=0$, we have
	\begin{align*}
		\int_{\mathbb R^2\times\Omega_2}E_1u(x,y)\frac{\partial\psi(x,y)}{\partial y_1}\,dx\,dy
		&=\int_{\mathbb R^2}\int_{P_1(\Omega_2)}\int_{S_1^{\check y_1}}E_1u(x,y)\frac{\partial\psi(x,y)}{\partial y_1}\,dy_1\,d\check y_1\,dx\\
		&=-\int_{\mathbb R^2}\int_{P_1(\Omega_2)}\int_{S_1^{\check y_1}}\frac{\partial E_1u(x,y)}{\partial y_1}\psi(x,y)\,dy_1\,d\check y_1\,dx\\
		&=-\int_{\mathbb R^2\times\Omega_2}\frac{\partial E_1u(x,y)}{\partial y_1}\psi(x,y)\,dx\,dy.
	\end{align*}
	
	In conclusion, we have showed that the linear extension operator $E_1$ is bounded from $C^\infty(\Omega_1\times\Omega_2)\cap L^\infty(\Omega_1\times\Omega_2)\cap W^{1,1}(\Omega_1\times\Omega_2)$ to $W^{1,1}(\mathbb R^2\times\Omega_2)$. Since $C^\infty(\Omega_1\times\Omega_2)\cap L^\infty(\Omega_1\times\Omega_2)\cap W^{1,1}(\Omega_1\times\Omega_2)$ is dense in $W^{1,1}(\Omega_1\times\Omega_2)$, $E_1$ extends to a bounded linear extension operator from $W^{1,1}(\Omega_1\times\Omega_2)$ to $W^{1,1}(\mathbb R^2\times\Omega_2)$.
\end{proof}

\begin{proof}[Proof of Theorem 1.1]
	Regarding the first part of the claim, by Theorem~\ref{secIII:extension} we have a bounded extension operator $E_1:W^{1,1}(\Omega_1\times\Omega_2)\to W^{1,1}(\mathbb R^2\times\Omega_2)$, and it thus suffices to extend functions in $W^{1,1}(\mathbb R^2\times\Omega_2)$ to $W^{1,1}(\mathbb R^2\times\mathbb R^2)$. Given $u\in W^{1,1}(\mathbb R^2\times\Omega_2)$, define $\hat u(x,y)=u(y,x)$. Then $\hat u\in W^{1,1}(\Omega_2\times\mathbb R^2)$ and the desired extension is obtained via Theorem~\ref{secIII:extension} as $\Omega_2\subset\mathbb R^2$ is a $W^{1,1}$-extension domain.
	
	Towards the second part, by symmetry, it suffices to prove that $\Omega_1\subset\mathbb R^2$ must be a $W^{1,1}$-extension domain whenever $\Omega_1\times\Omega_2$ is such a domain.
	
	Given $u\in W^{1,1}(\Omega_1)$, define $v(x,y)=u(x)$. Then $v\in W^{1,1}(\Omega_1\times\Omega_2)$ since $\Omega_2$ has finite measure. Let $Ev\in W^{1,1}(\mathbb R^2\times\mathbb R^2)$ be an extension of $v$ with $\|Ev\|_{W^{1,1}(\mathbb R^4)}\le C\|v\|_{W^{1,1}(\Omega_1\times\Omega_2)}$. By Fubini's theorem and the ACL-characterization of $W^{1,1}$, for almost every $y\in\Omega_2$ the slice $Ev(\cdot,y)$ extends $u$ and
	\[
	\int_{\Omega_2}\|Ev(\cdot,y)\|_{W^{1,1}(\mathbb R^2)}\,dy
	\le \|Ev\|_{W^{1,1}(\mathbb R^4)}
	\le C|\Omega_2|\|u\|_{W^{1,1}(\Omega_1)}.
	\]
	Thus we may choose such a slice $w=Ev(\cdot,y)$ with $\|w\|_{W^{1,1}(\mathbb R^2)}\le C\|u\|_{W^{1,1}(\Omega_1)}$. This allows us to infer that $\Omega_1$ must be a $W^{1,1}$-extension domain.
\end{proof}

\section*{Acknowledgments}

The author would like to thank Professor Zheng Zhu for suggesting this research topic and providing helpful suggestions.

\section*{Declaration of AI Use}

Generative AI tools were used solely for language polishing and assistance in drafting the background material.  The author takes full responsibility for the content of this paper.

\end{document}